\documentclass[11pt,a4paper]{article}
\usepackage[T1]{fontenc}
\usepackage[utf8]{inputenc}
\usepackage{lmodern}
\usepackage[margin=26mm]{geometry}
\usepackage{amsmath}
\usepackage{amssymb,amsthm,mathtools,abstract}
\usepackage{microtype}
\usepackage[colorlinks=true,linkcolor=blue,citecolor=blue,urlcolor=blue]{hyperref}
\allowdisplaybreaks
\numberwithin{equation}{section}
\newtheorem{theorem}{Theorem}[section]
\newtheorem{conjecture}[theorem]{Conjecture}
\newtheorem{proposition}[theorem]{Proposition}
\newtheorem{lemma}[theorem]{Lemma}
\newtheorem{corollary}[theorem]{Corollary}

\theoremstyle{definition}
\newtheorem{definition}[theorem]{Definition}
\theoremstyle{plain}
\hypersetup{pdftitle={Lorentzian polynomial for the BGW quadratic},
  pdfauthor={Xuanyu Huang, Kefeng Liu, Hao Xu, Yanhui Zhi},
  bookmarksnumbered=true,bookmarksdepth=2}
\newcommand{\E}{\mathbb{E}}
\newcommand{\Prob}{\mathbb{P}}

\newcommand{\Sp}{\mathfrak h}
\newcommand{\I}{\mathbf{1}}

\newcommand{\Addresses}{{% additional braces for segregating \footnotesize
  \bigskip
  \footnotesize

  Xuanyu Huang, \textsc{Mathematical Science Research Center, Chongqing University of Technology, Chongqing, 400054, China}\par\nopagebreak
  \textit{E-mail address}: \texttt{Hxuanyu98@gmail.com}

  \medskip

  Kefeng Liu, \textsc{Mathematical Science Research Center, Chongqing University of Technology, Chongqing, 400054, China}\par\nopagebreak
  \textit{E-mail address}: \texttt{kefengliu@cqut.edu.cn}

  \medskip

  Hao Xu, \textsc{Mathematical Science Research Center, Chongqing University of Technology, Chongqing, 400054, China}\par\nopagebreak
  \textit{E-mail address}: \texttt{haoxu@cqut.edu.cn}

\medskip

Yanhui Zhi, \textsc{Mathematical Science Research Center, Chongqing University of Technology, Chongqing, 400054, China}\par\nopagebreak
  \textit{E-mail address}: \texttt{zhiyh@cqut.edu.cn}
}}

\newcommand{\ones}{\mathbf{1}}
\newcommand{\diag}{\operatorname{diag}}
\newcommand{\HH}{\operatorname{Hess}}
\newcommand{\Chat}{\widehat C}
\newcommand{\A}{\mathcal{A}}
\newcommand{\B}{\mathcal{B}}
\newcommand{\T}{\mathcal{T}}

\title{Lorentzian polynomial for the BGW quadratic}
\author{Xuanyu Huang \qquad Kefeng Liu \qquad Hao Xu \qquad Yanhui Zhi}
\date{}
\makeatletter
\providecommand{\MT@suspend@tagging}{}
\makeatother
\begin{document}
\maketitle
\begin{abstract}
Yang and Zhang proved the strict monotonicity conjecture of Guo, Norbury,
Yang and Zagier for normalized Br\'ezin--Gross--Witten numbers. We give a new proof of
the conjecture of Guo--Norbury--Yang--Zagier via strict Lorentzianity of a quadratic polynomial indexed by
partitions. A proof using the KdV recursion and weighted beta integrals
gives quantitative estimates for the gaps. For partitions of $s$ we show
that the smallest gap is asymptotic to $\pi^{-3/2}s^{-3/2}4^{-s}$ and
identify the unique closest pair for all sufficiently large $s$. We also
derive limiting laws for the logarithms of the absolute Hessian eigenvalues,
both at fixed partition length and over all partitions.
\end{abstract}

{\footnotesize\tableofcontents}

\section{Main results}\label{sec:main}
How close can two distinct normalized BGW numbers of the same genus be?
The answer depends on a cancellation between almost balanced partitions.
We first relate the ordering of the numbers to a Hessian signature, then
use the size of the gaps to study the spectrum of that Hessian.

\subsection{The BGW quadratic}
For a nonnegative tuple $\alpha=(\alpha_1,\ldots,\alpha_r)$ of sum $s$, the normalized BGW number is defined by~\cite[(6)]{GNYZ}
\begin{equation}\label{eq:normalization}
 C(\alpha)=\frac{2^{2s+1}\prod_{j=1}^r(2\alpha_j+1)!!}{(2s+r-1)!}
 \int_{\overline{\mathcal M}_{s+1,r}}\Theta_{s+1,r}\prod_{j=1}^r\psi_j^{\alpha_j}.
\end{equation}
Write each partition in weakly increasing order, omitting zero parts.
For two partitions $\lambda,\mu$ of the same integer, write $\lambda\prec\mu$
if $\ell(\lambda)<\ell(\mu)$, or if their lengths are equal and
$\lambda_j<\mu_j$ at the first index $j$ where they differ.

\begin{conjecture}[Guo--Norbury--Yang--Zagier~{\cite[Conjecture~2]{GNYZ}}]\label{conj:GNYZ}
For every $g\ge 2$ and any two partitions $\lambda,\mu$ of $g-1$,
\[
 \lambda\prec\mu\quad\Longrightarrow\quad C(\lambda)<C(\mu).
\]
\end{conjecture}

Yang and Zhang~\cite[Theorem~1.3]{YZ} proved Conjecture~\ref{conj:GNYZ}
using the BKP hierarchy. Their $C_0$ agrees with~\eqref{eq:normalization},
and they call $\prec$ the colexicographic order.

Fix $s=g-1\ge1$. List the partitions of $s$ as
$\lambda_1\prec\cdots\prec\lambda_m$ and put $c_i=C(\lambda_i)$.
Conjecture~\ref{conj:GNYZ} asserts that $c_1<\cdots<c_m$.

\begin{theorem}\label{thm:main}
For every $s\ge1$, the quadratic polynomial
\begin{equation}\label{eq:quadratic}
 Q_s(x)=\frac12\sum_{i,j=1}^{m}c_{\max(i,j)}x_ix_j
\end{equation}
is strictly Lorentzian.
\end{theorem}

Proposition~\ref{prop:signature} shows that Theorem~\ref{thm:main} and
Conjecture~\ref{conj:GNYZ} are equivalent.
In Sections~\ref{sec:kdv}--\ref{sec:induction}
we prove Theorem~\ref{thm:main} using the KdV recursion and weighted beta integrals. Padding
partitions with zeros handles changes in length within the same proof.
The estimates for individual gaps will be important even after we know
their signs.

\subsection{Lorentzian polynomials}
We use the definition of Br\"and\'en and Huh~\cite[Definition~2.1 and
Theorem~2.25]{BH} in the factorial normalization of
Hashemi~\cite[Definitions~2.3 and~2.4]{H}.

\begin{definition}\label{def:lorentzian}
Let $f(x)=\sum_{|\alpha|=d}a_\alpha x^\alpha/\alpha!$ be a real homogeneous
polynomial in $N\ge1$ variables, where $\alpha!=\prod_i\alpha_i!$ and
missing coefficients are zero. Let $e_i$ be the $i$th coordinate vector.
For $d\ge2$ and $|\beta|=d-2$, set
\[
 H_\beta(f)=\HH(\partial^\beta f)
   =\bigl(a_{\beta+e_i+e_j}\bigr)_{1\le i,j\le N}.
\]
The polynomial is \emph{strictly Lorentzian} if every $a_\alpha>0$ and
each $H_\beta(f)$ has one positive and $N-1$ negative eigenvalues.
It is \emph{Lorentzian} if it is a coefficientwise limit of strictly
Lorentzian polynomials of the same degree in the same variables.
For $d=0,1$ the two conditions mean that the coefficients are positive
and nonnegative, respectively.
\end{definition}

Equivalently, for $d\ge2$ Lorentzianity requires nonnegative coefficients,
at most one positive eigenvalue for each $H_\beta(f)$, and an
$M$-convex support $S=\{\alpha:a_\alpha>0\}$. This last condition means
that whenever $\alpha,\alpha'\in S$ and $\alpha_i>\alpha'_i$, there is
a $j$ with $\alpha_j<\alpha'_j$ such that both $\alpha-e_i+e_j$ and
$\alpha'+e_i-e_j$ belong to $S$.

Hashemi~\cite[Theorem~A]{H} proved Lorentzianity, allowing the zero
polynomial, for exponential generating polynomials of mixed $\psi$-,
$\kappa$- and $\lambda$-intersections on moduli spaces of stable curves.
In our companion manuscript~\cite[Theorem~1.1]{HLXZ} we prove strict
Lorentzianity for the corresponding super intersections with the Norbury
class. In both constructions each variable records one insertion.

To see how normalization affects the comparison, fix a tuple $P$ and
write $C_t=C(P,t,b-t)$, where $|P|+b=s$ and $|P|$ is the sum of the
entries. Let $I_t$ be the integral in~\eqref{eq:normalization} for this
tuple. The two-variable inequality in~\cite[(1.4)]{HLXZ} gives
$I_t^2>I_{t-1}I_{t+1}$ for $0<t<b$. Since $C_t/I_t$ is a constant
multiple of $(2t+1)!!(2b-2t+1)!!$, this yields
\[
 \frac{C_t^2}{C_{t-1}C_{t+1}}>
 \frac{(2t+1)(2b-2t+1)}{(2t+3)(2b-2t+3)} .
\]
The right side is less than one. This estimate alone leaves open even
log-concavity of the normalized slice. Yang and Zhang prove strict
concavity of that slice in~\cite[Theorem~1.1]{YZ}. The quadratic
in~\eqref{eq:quadratic} assigns a variable to each whole partition, so
its Hessian also compares partitions of different lengths.

\subsection{Equivalence with Conjecture~\ref{conj:GNYZ}}
\begin{proposition}\label{prop:signature}
The polynomial $Q_s$ is strictly Lorentzian if and only if $c_1<\cdots<c_m$.
\end{proposition}
\begin{proof}
Let $H=\HH Q_s$, so $H_{ij}=c_{\max(i,j)}$. All coefficients are
positive by~\cite[Lemma~1]{GNYZ}, so Definition~\ref{def:lorentzian} reduces strict Lorentzianity
to the signature $(1,m-1)$ of $H$. In the standard basis put
\[
 b_i=e_i-e_{i+1}\quad(i<m),\qquad b_m=e_m,\qquad
 V=(b_1\ \cdots\ b_m).
\]
For $i<m$, the first $i$ coordinates of $Hb_i$ are $c_i-c_{i+1}$ and
the rest vanish. Also $Hb_m=c_m\ones$. Consequently
\begin{equation}\label{eq:inertia}
 V^\top H V=\diag(c_1-c_2,\ldots,c_{m-1}-c_m,c_m).
\end{equation}
Since $V$ is invertible and $c_m>0$, Sylvester's law of inertia gives
the equivalence. For $s=1$ the matrix has just one entry, which is positive.
\end{proof}

\subsection{Applications}
Guo, Norbury, Yang and Zagier~\cite[Sections~6 and~8]{GNYZ} study the
range of values at a given length and the size of individual deficits.
For related asymptotics of deficits at fixed length see also~\cite{He}.
We ask for the smallest distance between \emph{any} two distinct values
at a given genus, and for the distribution of the eigenvalues of
$H_s=\HH Q_s$.

Theorem~\ref{thm:closest} identifies the closest pair for all sufficiently
large $s$. For $s=2k$ the closest pair is $(k-1,k+1)$ and $(k,k)$.
For $s=2k+1$ a common part $1$ is added to both. The gap gives the
exact tolerance for simultaneous errors in the $c_i$ in
Corollary~\ref{cor:radius}.

Theorems~\ref{thm:fixed} and~\ref{thm:full} show that the second-largest
part determines two limiting laws for the logarithms of the absolute
eigenvalues. At fixed length, the limit involves the binary entropy of the
second-largest coordinate of a uniform simplex point. For the full matrix, a different
centering and scaling lead to the negative logarithm of a gamma random
variable. We have not found these spacing and spectral results in the
works cited here.

\subsection{One comparison for both parts of the order}\label{subsec:comparison}
Take two partitions in the prescribed order. At equal length, remove their
longest common initial segment $P$, leaving tails $D,E$. For unequal
lengths, prepend zeros to the shorter partition to match the longer one and
take $P=\varnothing$. This preserves $C$ by~\cite[(8)]{GNYZ}. In both cases
\[
 |D|=|E|,\qquad \ell(D)=\ell(E)=n\ge2,\qquad \min D<\min E,
\]
where $|D|$ means the sum of entries. We prove $C(P,E)>C(P,D)$ for
any positive common tuple $P$, including the empty one, when $D,E$ are
positive. We also allow zeros in $D$ when $P=\varnothing$. All subsets in
the proof are subsets of labels, including when entries coincide.

\

\noindent{\bf Disclosure of AI assistance.}
GPT was used as an assistive tool for literature search
and proof development.
The authors take full responsibility for all content of this paper.

\section{The positive KdV identity}\label{sec:kdv}
Give an entry $d$ weight $2d+1$ and let $X(T)$ be the total weight of a
tuple $T$. Define
\[
 \gamma(x)=\frac{\Gamma(x/2+1)^2}
 {\pi\Gamma((x+1)/2)\Gamma((x+3)/2)},\quad
 G(x)=\pi\gamma(x),\quad
 \Chat(T)=\frac{C(T)}{\gamma(X(T))}.
\]
We will use $G(x)\nearrow1$ and, for $x\ge1$,
\begin{equation}\label{eq:gamma}
 G(x)=\prod_{j\ge0}\left(1-\frac1{(x+2+2j)^2}\right)
 \ \ge\ 1-\frac1{2(x+1)}\ \ge\ \frac{x+1}{x+2}.
\end{equation}
The product follows from the gamma recurrence and Stirling's formula. For the
first bound use $\prod(1-a_j)\ge1-\sum a_j$ and telescope the majorant
$1/(t^2-1)=\tfrac12(1/(t-1)-1/(t+1))$ at $t=x+2+2j$.

\subsection{The inputs from BGW theory}
For $T=(a,R)$, $X=X(T)$, $q_I=X(I)$, the KdV recursion gives
\begin{equation}\label{eq:kdv}
 C(a+1,R)-\frac{\gamma(X+2)}{\gamma(X)}C(a,R)
 =\sum_{\varnothing\ne I\subseteq R}
 K(X,q_I) C(I)C(a,R\setminus I),
\end{equation}
\[
 K(X,q)=\frac{(4X-2q+8)(q+1)!(X-q)!}{(X+3)!}
 =\beta(X,q)-\beta(X+2,q),\quad
 \beta(X,q)=\frac{2q!(X-q)!}{(X+1)!}.
\]
To derive~\eqref{eq:kdv} for tuples that may contain zeros, we use the
BGW hierarchy in~\cite[(32)--(33), (41)]{GNYZ}.
Write $H_T=(X(T)+1)!\,C(T)/2$, $H_{\varnothing}=1/8$. The Leibniz
rule in the Lenard recursion gives
\[
 H_{(a+1,R)}=(X+2)(X+3)H_T+
 \sum_{I\subseteq R}\left(8+\frac{4(q_I+2)}{X-q_I+1}\right)
 H_I H_{(a,R\setminus I)} .
\]
This includes labels of weight one, which act as $x$-derivatives.
Separating $I=\varnothing$ and dividing by $(X+3)!/2$ yields~\eqref{eq:kdv}.

By BGW positivity and~\eqref{eq:kdv}, $C$ increases with
each coordinate, while $\Chat$ is nondecreasing. The leading asymptotic
of~\cite[Theorem~1]{GNYZ} gives $\Chat(a+t,R)\to1$. Hence $C(T)\le\gamma(X)<1/\pi$,
with equality in the first inequality for a singleton by~\eqref{eq:kdv}. By inserting zeros
and increasing coordinates we also have $C(T)\ge\gamma(2d+1)$ for each
entry $d$ of $T$.

Divide~\eqref{eq:kdv} by $\gamma(X+2)$ and telescope. With $y=X+2t$ we get
\begin{equation}\label{eq:deficit}
 1-\Chat(a,R)=
 \sum_{t\ge0}\sum_{\varnothing\ne I\subseteq R}
 \frac{K(y,q_I)}{\gamma(y+2)}C(I)C(a+t,R\setminus I).
\end{equation}
The series is convergent with nonnegative terms. We also have the exact identity
\begin{equation}\label{eq:beta}
 \sum_{t\ge0} K(X+2t,q)=\beta(X,q)
 =2\int_0^1 x^q(1-x)^{X-q}\,dx.
\end{equation}

\section{Subtracting the two deficits}\label{sec:deficits}
Write $u=2\min D+1$, $Y=X(D)=X(E)$, $X=Y+X(P)$. Every weight
of $E$ is at least $u+2$, so $Y\ge n(u+2)$. One weight of $D$ is $u$.
Its largest weight must therefore be at least $u+4$, since the weights are odd.
Set
\[
 \Delta_P=\Chat(P,E)-\Chat(P,D),\qquad
 \B_P(X,u)=\sum_{S\subseteq P}\beta(X,u+q_S)>0.
\]
\subsection{Separating the common entries}
Distinguish one largest entry in each tail. Subtract the instance of~\eqref{eq:deficit} for
$(P,E)$ from that for $(P,D)$. Let $F_P$ be the difference contributed by
subsets meeting the tail. All other subsets are contained in $P$, giving
\begin{equation}\label{eq:subtract}
 \Delta_P=F_P-\T_P\Delta,\qquad
 \T_P\Delta=
 \sum_{\varnothing\ne I\subseteq P}\sum_{t\ge0}
 K(y,q_I) C(I)\frac{\gamma(y-q_I)}{\gamma(y+2)}
 \Delta^{(t)}_{P\setminus I}.
\end{equation}
Here $y=X+2t$, and the superscript means that each distinguished entry
has been increased by $t$. These comparisons have the same $u,n$, weight
$Y+2t$, and fewer common entries. The operator has nonnegative coefficients.

Put $f_w(x)=x^w+(1-x)^w$, $W(x)=\prod_{p\in P}f_{2p+1}(x)$, and
$\phi_v=x^v(1-x)^{Y-v}+x^{Y-v}(1-x)^v$. By symmetry and~\eqref{eq:beta},
\[
 \B_P=\int_0^1 W\phi_u\,dx,\qquad
 \A(T)=\int_0^1 W(x)\left(\prod_{d\in T}f_{2d+1}(x)-f_Y(x)\right)dx
 \quad(T=D,E).
\]
For either tail $T$, the sum of raw kernels in $F_P$ is $\A(T)$.
Indeed,~\eqref{eq:beta} gives a beta factor for each subset meeting the tail and excluding
the distinguished entry. Pair it with its complement using
$\beta(X,q)=\beta(X,X-q)$ after summing over $t$. These pairs cover exactly
the terms of the product with a nonempty proper tail subset, since the empty
and full tail contributions were removed by $f_Y$.

\subsection{The contribution of a smallest entry}
Define $L=\pi\gamma(u)\gamma(u+4)$, $U(Y)=1/(\pi^2\gamma(Y+2))$.
Each coefficient multiplying a kernel in~\eqref{eq:deficit} is at most $U(Y)$.
For $D$, keep only subsets consisting of one fixed smallest tail entry and
any $S\subseteq P$. The two factors $C$ are at least $\gamma(u)$ and
$\gamma(u+4)$, since the distinguished entry stays in the complement.
Thus~\eqref{eq:beta} gives
\begin{equation}\label{eq:bounds}
 L\B_P-U(Y)\A(E)\ \le\ F_P\ \le\ U(Y)\A(D).
\end{equation}
The ratio $L/U(Y)=G(u)G(u+4)G(Y+2)$ is the key quantity. We need its
excess over $\A(E)/\B_P$ to cover the common-entry contribution in~\eqref{eq:subtract}.
Only the lower bound in~\eqref{eq:bounds} is needed when the common tuple is empty.

\section{Two estimates for the beta integrals}\label{sec:integrals}
Set $R_2=1,\ R_3=3,\ R_n=5n/4$ for $n\ge4$, and $z=(u+1)/(u+2)$.
\begin{lemma}\label{lem:tails}
We have
\begin{equation}\label{eq:tails}
 \A(E)\le\theta_n\B_P,\qquad
 \theta_2=\frac{(u+1)(u+2)}{(u+3)(u+4)},\qquad
 \theta_n=\tfrac34 z\quad(n\ge3).
\end{equation}
When $u\ge3$, we also have $\A(D)\le R_n\B_P$.
\end{lemma}
\begin{proof}

For $u\le v\le Y/2$, $W$ decreases weakly on $[0,1/2]$, while
$\phi_v/\phi_u$ increases weakly there. Indeed, for $r=\log((1-x)/x)$
the ratio is $\cosh((Y/2-v)r)/\cosh((Y/2-u)r)$, decreasing in $r$.
The covariance inequality for functions of opposite monotonicity with measure
$\phi_u\,dx$, followed by symmetry, gives
\begin{equation}\label{eq:covariance}
 \frac{\int_0^1 W\phi_v\,dx}{\int_0^1 W\phi_u\,dx}
 \le\frac{\int_0^1 \phi_v\,dx}{\int_0^1 \phi_u\,dx}
 =\frac{\binom Yu}{\binom Yv}.
\end{equation}
Suppose all $n$ weights in $T$ are at least $A\ge u$, $A\ge3$.
Pair complementary subsets. In a pair of sizes $k,n-k$ with $k\le n/2$,
the smaller weight is at least $kA$. By~\eqref{eq:covariance}, and then by decreasing $Y$
to $nA$ in each binomial ratio, we obtain
\begin{equation}\label{eq:ratio}
 \frac{\A(T)}{\B_P}
 \le \sum_{1\le k\le n/2}^{*}\binom nk
 \frac{\binom{nA}{u}}{\binom{nA}{kA}}
 \le R_n\frac{\binom{nA}{u}}{\binom{nA}{A}}.
\end{equation}
The star gives half weight at $k=n/2$. In the first step the ratio
$\binom Yu/\binom Y{kA}$ is nonincreasing in $Y$, since increasing $Y$
by one multiplies it by $(Y+1-kA)/(Y+1-u)$. The second bound is immediate
for $n=2,3$. For $n\ge4$ use
\[
 \frac{\binom{nA}{kA}}{\binom{nA}{A}}
 =\prod_{j=1}^{k-1}\prod_{i=1}^A\frac{(n-j-1)A+i}{jA+i}
 \ge\left(\frac{\binom nk}{n}\right)^A.
\]
Each inner factor is at least $(n-j)/(j+1)$. As $\binom nk\ge n(n-1)/2$
for $2\le k\le n/2$, the multiplier is at most
$n[1+\frac{n-3}{2}(\frac2{n-1})^{A-1}]\le 5n/4$.

Use $A=u$ for the claimed bound on $D$ when $u\ge3$.
For $E$ use $A=u+2$. The last ratio in~\eqref{eq:ratio} is
\[
 \frac{A(A-1)}{((n-1)A+1)((n-1)A+2)}
 <\frac{z}{(n-1)^2}.
\]
At $n=2$ it equals $\theta_2$. For $n\ge3$, $R_n/(n-1)^2\le3/4$,
proving~\eqref{eq:tails}.
\end{proof}

\section{Proof of the main theorem}\label{sec:induction}
\begin{lemma}\label{lem:common}
If $P\ne\varnothing$, then $u\ge3$ and
\begin{equation}\label{eq:common}
 \T_P\B\le\eta(Y)\B_P,\qquad
 \eta(Y)=\frac{2}{5\pi(Y+1)}.
\end{equation}
\end{lemma}
\begin{proof}
In~\eqref{eq:subtract} replace the child difference by $\B_{P\setminus I}(y-q_I,u)$.
Bound $C(I)\le1/\pi$ and the gamma ratio by $1$. In a summand of this
child sum let $p=q_I,\ w=u+q_S,\ h=p+w$ for $S\subseteq P\setminus I$.
Direct cancellation gives
\[
 K(y,p)\beta(y-p,w)
 =2\frac{2y-p+4}{2y-h+4}\frac{(p+1)!w!}{(h+1)!}
 \frac{K(y,h)}{y-p+1}
 \le\frac{4}{Y+1}\frac{K(y,h)}{\binom hp}.
\]
Here the first ratio is at most $2$, $y-p\ge Y$, and $(p+1)/(h+1)\le1$.
Sum in $t$ by~\eqref{eq:beta} and group by $V=I\cup S$. For $m=\#V\ge1$,
$h=u+q_V$ and $k=\#I$, Vandermonde's identity gives
\[
 \binom h{q_I}\ge\binom mk\binom{h-m}{q_I-k}
 \ge\binom mk\binom{h-m}2.
\]
Indeed $q_I-k\ge2$ and its complementary index is at least $u$.
As $h-m\ge2m+3$, summing over $I$ first at fixed $k$ gives
\[
 \sum_{\varnothing\ne I\subseteq V}\binom h{q_I}^{-1}
 \le \frac{m}{\binom{2m+3}2}\le\frac1{10}.
\]
This proves~\eqref{eq:common} after summing the remaining $\beta(X,u+q_V)$ over $V$.
\end{proof}

\begin{proof}[Proof of Theorem~\ref{thm:main}]
We induct on the number of common entries, proving $0<\Delta_P$ and, for
$u\ge3$, $\Delta_P\le U(Y)R_n\B_P$. The upper bound follows from
\eqref{eq:subtract}--\eqref{eq:tails} and nonnegativity of the child differences. Using their upper bounds,
$U(Y+2t)\le U(Y)$, and~\eqref{eq:common} gives
\begin{equation}\label{eq:gap}
 \Delta_P\ge U(Y)\B_P
 \left[G(u)G(u+4)G(Y+2)-\theta_n-R_n\eta(Y)\right].
\end{equation}
For $P=\varnothing$ there is no subtracted term, so~\eqref{eq:gap} holds also for
$u=1$, without needing any upper bound for $\A(D)$.

For $n\ge3$, $G(u)\ge z$ by~\eqref{eq:gamma}. Its first bound gives
$G(u+4),G(Y+2)\ge11/12$ since both arguments are at least $5$.
After subtracting $\theta_n$ this leaves at least $13/216$, since
$z\ge2/3$. Also $R_n\eta(Y)<1/18$ since $Y\ge3n$.
Thus the bracket in~\eqref{eq:gap} exceeds $1/216$.
For $n=2$, the product is at least
\[
 \frac{u+1}{u+2}\frac{u+5}{u+6}\frac{2u+7}{2u+8}
 >\frac{u+1}{u+4}.
\]
Subtracting $\theta_2$ leaves more than
$(u+1)/((u+3)(u+4))>2/(15(2u+5))>\eta(Y)$.
Thus $\Delta_P>0$. Multiplication by $\gamma(X)>0$ gives every required
gap, and~\eqref{eq:inertia} proves strict Lorentzianity.
\end{proof}

\section{The positive cone and the inverse Hessian}\label{sec:cone}
The change of basis in~\eqref{eq:inertia} gives two elementary consequences.
Write $g_i=c_{i+1}-c_i$ for $i<m$ and $S_i(x)=x_1+\cdots+x_i$.

\begin{proposition}\label{prop:cone}
In the coordinates $S_i$ the quadratic takes the form
\begin{equation}\label{eq:cone}
 2Q_s(x)=c_mS_m(x)^2-\sum_{i=1}^{m-1}g_iS_i(x)^2 .
\end{equation}
The component of $\{Q_s>0\}$ containing $e_m$ is the hyperbolicity cone
\[
 \mathcal C_s=
 \left\{x:S_m(x)>0,\quad
 c_mS_m(x)^2>\sum_{i<m}g_iS_i(x)^2\right\}.
\]
For $x,y\in\mathcal C_s$,
\begin{equation}\label{eq:reverse-CS}
 x^\top H_s y\ge 2\sqrt{Q_s(x)Q_s(y)},
\end{equation}
with equality exactly when $x$ and $y$ are positively proportional.
\end{proposition}
\begin{proof}
The $(i,j)$ entry of the matrix on the right of~\eqref{eq:cone} is
$c_m-\sum_{k=\max(i,j)}^{m-1}g_k=c_{\max(i,j)}$.
In the coordinates
\[
 (v,t)=\bigl(\sqrt{g_1}S_1,\ldots,
 \sqrt{g_{m-1}}S_{m-1},\sqrt{c_m}S_m\bigr)
\]
we have $2Q_s=t^2-\|v\|^2$. Translation along $e_m$ varies only $t$,
so the two roots are real and the chosen component is $t>\|v\|$.
For $y$ with coordinates $(w,u)$, Cauchy--Schwarz gives
$x^\top H_s y\ge tu-\|v\|\|w\|>0$. The square of this lower bound
equals $4Q_s(x)Q_s(y)+(t\|w\|-u\|v\|)^2$.
Equality in both steps is equivalent to $v/t=w/u$.
\end{proof}

\begin{proposition}\label{prop:certificates}
Let $H_s^{(k)}$ be the leading $k\times k$ block of $H_s$. For $1\le k\le m$,
\begin{equation}\label{eq:minors}
 \det H_s^{(k)}=(-1)^{k-1}c_k\prod_{i=1}^{k-1}g_i.
\end{equation}
The inverse Hessian is tridiagonal. Its quadratic form is
\[
 y^\top H_s^{-1}y=\frac{y_m^2}{c_m}
       -\sum_{i=1}^{m-1}\frac{(y_i-y_{i+1})^2}{g_i}.
\]
\end{proposition}
\begin{proof}
Apply~\eqref{eq:inertia} to the first $k$ values and take determinants,
using $\det V=1$ in every dimension. In full dimension we have
$H_s^{-1}=V\diag(-1/g_1,\ldots,-1/g_{m-1},1/c_m)V^\top$.
Expanding gives the formula, with an empty sum when $s=1$.
\end{proof}

\section{The smallest gap and stability of the signature}\label{sec:spacing}
Let $m=p(s)$ be the number of positive partitions of $s$. For $s\ge2$
write
\[
 g_i=c_{i+1}-c_i\quad(1\le i<m),\qquad
 \delta_s=\min_{i<m}g_i=\min_{\substack{\lambda,\mu\vdash s\\\lambda\ne\mu}}|C(\lambda)-C(\mu)|.
\]
In the last minimum both partitions have size $s$. We use
$A\ll B$ to mean $|A|\le C B$ for an absolute constant $C$, with
subscripts indicating any permitted dependence. We write $A\asymp B$
when $A\ll B$ and $B\ll A$ for positive quantities.

\begin{theorem}\label{thm:closest}
For all sufficiently large $s$ there is a unique unordered pair attaining
$\delta_s$. It is given by
\[
 \begin{array}{c|cc}
  s & \lambda & \mu\\ \hline
  2k   &(k-1,k+1)&(k,k)\\
  2k+1 &(1,k-1,k+1)&(1,k,k).
 \end{array}
\]
Put $L_s=4/[\pi^2(2s+1)(2s+2)\binom{2s}{s}]$. Then
\begin{equation}\label{eq:closest}
 \delta_s=L_s\left(1+\frac{6\,\I_{\{s\ {\rm odd}\}}}{s}
                   +O(s^{-2})\right)
 \sim \pi^{-3/2}s^{-3/2}4^{-s}.
\end{equation}
\end{theorem}

The main issue is uniformity. Comparing a few fixed prefixes gives plausible
candidates, but the number and size of common entries can grow with $s$.
We first rule out long unequal tails, then use a uniform lower bound to
reduce the remaining comparisons to finitely many prefixes.

\subsection{Bounds for the first unequal tails}
\begin{lemma}\label{lem:gap-scale}
In the notation of Section~\ref{sec:deficits},
\begin{equation}\label{eq:gap-scale}
 C(P,E)-C(P,D)\gg
 \begin{cases}
   \B_P/(u+1),& n=2,\\
   \B_P, & n\ge3 .
 \end{cases}
\end{equation}
For $n=2$ and $u\ge3$ the same gap is $\ll\B_P$.
For $n\ge3$ it is $\gg4^{-s}$, where $s=|P|+|D|$.
\end{lemma}
\begin{proof}
The factor $\gamma(X)U(Y)$ in~\eqref{eq:gap} after undoing the
normalization is bounded above and below by positive constants.
For $n\ge3$ the bracket there exceeds $1/216$. For $n=2$ it exceeds
\[
 \frac{u+1}{(u+3)(u+4)}-\frac{2}{15(2u+5)}
 \ \ge\ \frac{1}{10(u+1)}\qquad (u\ge1).
\]
The upper bound follows from the simultaneous induction in
Section~\ref{sec:induction}.

Suppose $n\ge3$ and put $t=|D|=|E|$. Since $E$ is positive and
$Y=2t+n\ge n(u+2)$, we have $3\le n\le t$ and $u\le2t/n-1$.
Convexity gives $W(x)\ge4^{-|P|}$. For $1/4\le x\le1/3$,
\[
 4^t x^u(1-x)^{Y-u}
 \ge 4^t x^{2t/n-1}(1-x)^{2t+n-2t/n+1}.
\]
The logarithm of the right side is concave in the real variable $n$
on $[3,t]$, since the coefficient of $1/n$ is negative. Its values
before taking logarithms at $n=3$ and $n=t$ are
\[
 [4x^{2/3}(1-x)^{4/3}]^t\frac{(1-x)^4}{x},
 \qquad [4(1-x)^3]^t\frac{x}{1-x}.
\]
Both brackets are at least one and both remaining factors are at least
$1/3$. Integrating over this interval yields $\B_P\ge4^{-s}/36$.
\end{proof}

\subsection{An identity for a single transfer}
Suppose the unequal tails have length two. If the gap is minimal,
they must differ by one transfer, since each intermediate transfer
increases $C$. With a common prefix $P=(p_1,\ldots,p_r)$ write
\[
 D_P(a,b)=C(P,a+1,b)-C(P,a,b+1),\qquad b>a\ge0.
\]
Here $s=|P|+a+b+1$. For fixed $P$ and fixed sum of the last two entries the sequence is
strictly concave by Yang and Zhang~\cite[Theorem~1.1, $h=0$]{YZ}.
Thus successive increments strictly decrease up to the middle. The
smallest positive increment occurs on the last step, for which
$h=2(b-a)$ is $2$ or $4$ according as $s-|P|$ is even or odd.
These steps keep the prefix in increasing order. For $s\ge4$ a
minimizing two-entry comparison must therefore have $a\ge1$.

Set $X=2s+r$, the weight of $(P,a,b)$ before the increment. Let
$S\subseteq P$ be uniform among the $2^r$ labelled subsets, put
$T=P\setminus S$, and define
\[
 R=q_S-q_T,\qquad V_P=\E R^2=\sum_{j=1}^r(2p_j+1)^2,\qquad
 A_S=C(b,S)C(a,T).
\]
For $|y|<X+2$ introduce
\[
 b_X(y)=2\int_0^1[x(1-x)]^{X/2}
          \left(\frac{x}{1-x}\right)^{y/2}dx,\qquad F_X(y)=y b_X(y).
\]
In particular $b_X(y)=\beta(X,(X+y)/2)$ at admissible integer arguments.

\begin{lemma}\label{lem:transfer}
For a single transfer one has
\begin{equation}\label{eq:transfer}
 D_P(a,b)=\frac{2^r}{X+2}\E\big[F_X(h+R)A_S\big].
\end{equation}
\end{lemma}
\begin{proof}
Subtract~\eqref{eq:kdv} with distinguished entries $a$ and $b$ in
the same tuple. Terms indexed by subsets of $P$ cancel. Pair the term
indexed by $(b,S)$ with that indexed by $(a,T)$. Their products are the
same. For $q=2b+1+q_S$, the difference of kernels is
\[
 K(X,q)-K(X,X-q)=\frac{2q-X}{X+2}\,\beta(X,q),
 \qquad 2q-X=h+R .
\]
Summation gives~\eqref{eq:transfer}.
\end{proof}

\subsection{Uniform control of the prefix}
We need one uniform estimate for nonempty positive tuples $J$ of weight $w$,
\begin{equation}\label{eq:uniform-C}
 C(J)=\pi^{-1}\big(1-1/(2w)+O(w^{-2})\big).
\end{equation}
To see this, let $l=\ell(J)$. By~\eqref{eq:deficit} and~\eqref{eq:beta},
\[
 0\le 1-\Chat(J)\ll
 \frac1{w+1}\sum_{\varnothing\ne I\subsetneq J}\binom w{q_I}^{-1}
 \le \frac1{w+1}\frac{l-1}{\binom{w-l}2}=O(w^{-2}).
\]
Indeed, choosing one object per label in Vandermonde's identity gives
$\binom w{q_I}\ge\binom l{\#I}\binom{w-l}{q_I-\#I}$.
Both indices of the second choice are at least two, and $l\le w/3$.
The estimate follows by Stirling's expansion of $\gamma(w)$.

\begin{lemma}\label{lem:prefix}
For $h\in\{2,4\}$ and $a\ge1$, uniformly in $P$,
\begin{equation}\label{eq:uniform-prefix}
 \frac{D_P(a,b)}{L_s}\ge
 \frac h2\left(1-\frac{C_*}{s}\right)
 \left(1+\frac{V_P}{8s}\right)
\end{equation}
for some absolute constant $C_*$ and all sufficiently large $s$.
For a fixed prefix the more precise expansion is
\begin{equation}\label{eq:fixed-prefix}
 \frac{D_P(a,b)}{L_s}
 =\frac h2\left(1+
 \frac{h^2+3V_P-4-3r}{4s}+O_P(s^{-2})\right).
\end{equation}
\end{lemma}
\begin{proof}
Pair $S$ and $T$ so that $R\ge0$, allowing the empty prefix to pair
with itself. The function $b_X$ is even with nonnegative Taylor
coefficients, by symmetrizing the integral into a hyperbolic cosine.
Also, writing $\psi_1$ for the trigamma function,
\[
 \frac{b_X''(0)}{b_X(0)}
 =\frac12\psi_1(X/2+1)\ge \frac{1}{X+2},
\]
by comparison of $\sum_{j\ge0}(X/2+1+j)^{-2}$ with its integral.
The odd powers in $F_X$ have nonnegative averages at $h+R,h-R$.
The first two powers alone give
\begin{equation}\label{eq:unweighted}
 B_R:=\frac{F_X(h+R)+F_X(h-R)}2
 \ge h b_X(0)\left(1+\frac{h^2+3R^2}{2(X+2)}\right)=:J_R.
\end{equation}

We claim that the corresponding weighted average
$M_{S,T}=(F_X(h+R)A_S+F_X(h-R)A_T)/2$ satisfies
\begin{equation}\label{eq:weighted}
 M_{S,T}\ge\pi^{-2}(1-O(X^{-1}))J_R
\end{equation}
with an absolute implied constant. If $R\le X/2$, the four weights in
$A_S,A_T$ are $(X\pm R\pm h)/2\ge X/4-2$.
Equation~\eqref{eq:uniform-C} gives $A_S=\pi^{-2}(1+O(X^{-1}))$
and $|A_S-A_T|=O(X^{-2})$, since corresponding weights for a given
subset change by only $h$. For $R\le h$ both terms are nonnegative.
For $R>h$, monotonicity of $b_X$ on the positive axis gives
\[
 \frac{|F_X(h-R)|}{2B_R}
 \le \frac{R-h}{2h}.
\]
Thus replacing $A_T$ by $A_S$ costs at most $O(B_R/X)$.

If $R>X/2$, the factorial formula gives for large $X$
\[
 \frac{b_X(R+h)}{b_X(R-h)}
 =\prod_{j=1}^h\frac{X+R-h+2j}{X-R-h+2j}
 \ge\left(\frac{X+R-h+2}{X-R+h}\right)^h\ge4.
\]
Since $1/16\le A_S,A_T\le1/\pi^2$, we have $M_{S,T}\ge F_X(h+R)/64$.
The quadratic Taylor lower bound for $b_X$ gives
$F_X(h+R)\ge(h+R)J_R/(3h)$. This proves~\eqref{eq:weighted}
also in this range, because $(h+R)/h$ tends uniformly to infinity.

Now average~\eqref{eq:weighted} and use~\eqref{eq:transfer}. Stirling's
formula gives
\[
 b_X(0)=2^{-X}\sqrt{2\pi/X}\big(1-3/(4X)+O(X^{-2})\big),
 \qquad L_s=\frac{2b_{2s}(0)}{\pi^2(2s+2)} .
\]
Since $X=2s+r\le3s$, it follows that
\[
 \frac{D_P(a,b)}{L_s}\ge
 \frac h2\left(\frac{2s}{X}\right)^{3/2}
 (1-O(s^{-1}))\left(1+\frac{3V_P}{2(X+2)}\right).
\]
Use $(X/(2s))^{3/2}\le1+r/s$, $V_P\ge9r$ and $X+2\le4s$.
Then $(1+3V_P/(8s))/(1+r/s)\ge1+V_P/(8s)$, proving
\eqref{eq:uniform-prefix}.

Finally let $P$ be fixed. Uniformly over its subsets, Stirling's
formula and~\eqref{eq:uniform-C} give
\[
 \frac{b_X(h+R)}{b_X(0)}
 =1+\frac{(h+R)^2}{2X}+O_P(X^{-2}),\qquad
 \pi^2 A_S=1-\frac2X+O_P(X^{-2}).
\]
In~\eqref{eq:transfer} use $\E(h+R)^3=h^3+3hV_P$ and
\[
 \frac{2^r b_X(0)(2s+2)}{b_{2s}(0)(X+2)}
 =1-\frac{3r}{4s}+O_P(s^{-2}).
\]
Collecting terms gives~\eqref{eq:fixed-prefix}.
\end{proof}

\begin{proof}[Proof of Theorem~\ref{thm:closest}]
The displayed candidate pairs have $h=2$ and fixed prefixes. By
\eqref{eq:fixed-prefix} each gives a gap $L_s(1+O(s^{-1}))$,
which is $o(4^{-s})$. Lemma~\ref{lem:gap-scale} excludes all tails
of length at least three for large $s$. For tails of length two, the
strict concavity argument reduces the problem to $h=2$ or $4$.
Equation~\eqref{eq:uniform-prefix} excludes $h=4$ and implies
$V_P=O(1)$ for every minimizer. There are now only finitely many
possible prefixes.

For $h=2$ the coefficient of $1/s$ in~\eqref{eq:fixed-prefix} is
$3(V_P-r)/4=3\sum_j p_j(p_j+1)$. We must have $|P|\equiv s\pmod2$.
The unique best prefix is empty for even $s$ and $(1)$ for odd $s$.
The remainders are uniform over the finite list, so the minimizers
are eventually unique. Stirling's formula gives~\eqref{eq:closest}.
\end{proof}

\subsection{Two sharp bounds from the smallest gap}
\begin{corollary}\label{cor:radius}
For $s\ge2$ the distance in the supremum norm from $(c_i)_{i=1}^m$
to the set of coefficient vectors for which~\eqref{eq:quadratic} fails
to be strictly Lorentzian is exactly $\delta_s/2$.
\end{corollary}
\begin{proof}
The bounds $1/4\le c_1\le c_m<1/\pi$ imply $\delta_s/2<c_1$.
If $\max_i|\widetilde c_i-c_i|\le\varepsilon<\delta_s/2$, then
$\widetilde c_1>0$ and $\widetilde c_{i+1}-\widetilde c_i
\ge g_i-2\varepsilon>0$ for every $i<m$.
Conversely, moving a closest pair to
its midpoint makes one diagonal entry in~\eqref{eq:inertia} vanish.
\end{proof}

\begin{corollary}\label{cor:rank-covariance}
Let $s\ge2$ and let $R$ be the rank of a random partition
$\Lambda=\lambda_R$ of $s$. For every nonconstant $R$ and every
strictly increasing function $\varphi$ on the ranks,
\[
 \operatorname{Cov}\big(C(\Lambda),\varphi(R)\big)
 \ge \delta_s\,\operatorname{Cov}\big(R,\varphi(R)\big)>0.
\]
The constant $\delta_s$ is optimal over all distributions of $R$.
\end{corollary}
\begin{proof}
Writing $p_i=\Prob(R=i)$, the covariance on the left is
\[
 \sum_{i<j}p_ip_j(c_j-c_i)\big(\varphi(j)-\varphi(i)\big).
\]
Apply $c_j-c_i\ge(j-i)\delta_s$ term by term. A distribution supported
on the two ranks of a closest pair attains equality.
\end{proof}

\paragraph{An exact check in small genera.}
For $2\le s\le35$, evaluation of~\eqref{eq:kdv} in rational arithmetic
over all $81\,154$ partitions in this range gives a unique smallest gap
at the stated pair, deleting zero parts for $s=2,3$. For example,
\[
 C(2,2)-C(1,3)=\frac{15}{229376},\qquad
 C(1,2,2)-C(1,1,3)=\frac{615}{20185088}.
\]
The supplementary script \texttt{verify-BGW-gaps.py} reproduces this
check with upper bound $35$. The asymptotic argument does not specify
the first $s$ from which the classification always holds.

\section{The distribution of the Hessian eigenvalues}\label{sec:spectrum}

The congruence in~\eqref{eq:inertia} gives the signs of the eigenvalues
but does not give their magnitudes. We show that it also determines the
limiting distribution of their logarithms. The relevant partition statistic
is the second-largest part, counted with multiplicity. All logarithms
in this section are natural.

\subsection{From ordered values to a spectrum}
Take any subsequence $d_1<\cdots<d_M$ of the numbers $c_i$. Let
$H=(d_{\max(i,j)})_{1\le i,j\le M}$ and put
\[
 w_i=d_{i+1}-d_i\quad(i<M),\qquad w_M=d_M.
\]
Write $\sigma_1\ge\cdots\ge\sigma_M$ for the absolute eigenvalues of
$H$, and $w_{(1)}\ge\cdots\ge w_{(M)}$ for the decreasing rearrangement
of the $w_i$.

\begin{lemma}\label{lem:singular}
For every $j$ we have
\begin{equation}\label{eq:singular}
 \tfrac14 w_{(j)}\le\sigma_j\le M^2w_{(j)},\qquad
 |\det H|=\prod_{i=1}^M w_i.
\end{equation}
In addition,
\[
 \frac1M\sum_{j=1}^{M}
 \big|\log\sigma_j-\log w_{(j)}\big|\le 2\log 4 .
\]
\end{lemma}
\begin{proof}
In dimension $M$ the matrix $V$ in~\eqref{eq:inertia} is the identity
minus a shift, so $\|V\|_2\le2$. Its inverse is triangular with all
entries on and below the diagonal equal to one, hence
$\|V^{-1}\|_2\le M$. The singular values of $V^\top H V$ are
$w_{(j)}$. Applying the singular value bound
$\sigma_j(ABC)\le\|A\|_2\|C\|_2\sigma_j(B)$ in both directions
gives the inequalities. Since $\det V=1$ we get the product formula.
The differences $\log w_{(j)}-\log\sigma_j$ sum to zero and are
bounded above by $\log4$. Their mean absolute value is twice the
mean of their positive parts.
\end{proof}

Let a partition of length $\ell\ge2$ be written as $(P,b,a)$, where
$a\ge b$ are its two largest parts. When $a-b\ge2$ its immediate
successor is $(P,b+1,a-1)$, both within the length block and in the full
order. Indeed this increases the latest possible entry by the smallest
possible amount. This is a special case of~\cite[Proposition~5.3]{YZ}.
Set $X=2s+\ell$ and $u=2b+1$. By Lemma~\ref{lem:gap-scale} its gap $w$
satisfies
\begin{equation}\label{eq:loggap}
 \frac{\beta(X,u)}{u+1}\ll w\ll \B_P(X,u)
 \le 2^{\ell-2}\beta(X,u).
\end{equation}
Indeed all indices $u+q_S$ lie in $[u,X-u]$, where $\beta(X,\cdot)$
is bounded by its value at the endpoints.

\subsection{Partitions of a fixed length}
Let $H_{s,\ell}$ be the principal submatrix of $H_s$ indexed by
partitions with exactly $\ell$ parts. Define
$\Sp(t)=-t\log t-(1-t)\log(1-t)$ for $0\le t\le1$, with $0\log0=0$.

\begin{theorem}\label{thm:fixed}
Fix $\ell\ge2$ and put $M=\dim H_{s,\ell}$. Let $T$ be the second-largest
coordinate of a uniform point on the simplex
$\{x_j\ge0:\sum_{j=1}^\ell x_j=1\}$. As $s\to\infty$ the empirical law of
\begin{equation}\label{eq:fixed-spectrum}
 -\frac{\log|\lambda_j(H_{s,\ell})|}{2s+\ell},\qquad 1\le j\le M,
\end{equation}
converges weakly to the law of $\Sp(T)$. Moreover,
\[
 \lim_{s\to\infty}\frac{-\log|\det H_{s,\ell}|}{(2s+\ell)M}
 =\E\Sp(T),\qquad
 \Prob(T>t)=\sum_{j=2}^{\ell}(-1)^j(j-1)\binom{\ell}{j}
 (1-jt)_+^{\ell-1}\quad(t\ge0),
\]
where $x_+=\max(x,0)$.
\end{theorem}
\begin{proof}
A uniformly chosen ordered positive composition of $s$ into $\ell$ parts,
divided by $s$, converges in law to the uniform simplex point by Riemann
sums. Compositions with any two entries differing by at most one
number $O_\ell(s^{\ell-2})$, since fixing the other $\ell-2$ entries
leaves at most three possibilities. The total number is
$\binom{s-1}{\ell-1}$. Outside this exceptional set sorting identifies
exactly $\ell!$ compositions per partition. Thus $b/s$ for uniform
partitions of length $\ell$ converges in law to $T$, and
$\Prob(a-b<2)=O_\ell(1/s)$.

By~\eqref{eq:loggap} and $\beta(X,u)=2/[(X+1)\binom Xu]$, Stirling's
formula gives, uniformly for $a-b\ge2$,
\[
 -X^{-1}\log w=\Sp(u/X)+O_\ell(\log s/s)
              =\Sp(b/s)+O_\ell(\log s/s).
\]
For the second equality use $|u/X-b/s|=O_\ell(1/s)$ and the logarithmic
bound on $|\Sp'|$ away from zero by at least $1/X$. For any exceptional
gap, Lemma~\ref{lem:gap-scale} and $\binom Xu\le2^X$ give
$-\log w=O_\ell(X)$, and the terminal value $d_M$ is bounded away
from zero. Lemma~\ref{lem:singular} now proves the spectral and determinant
limits since $\log M=O_\ell(\log s)$.

The probability that $j$ specified coordinates exceed $t$ is
$(1-jt)_+^{\ell-1}$ by translating and scaling the simplex.
Inclusion--exclusion for at least two such coordinates yields the stated
formula.
\end{proof}

For example, at $\ell=2$ the random variable $T$ is uniform on $[0,1/2]$.
By symmetry $\E\Sp(T)=\int_0^1\Sp(t)\,dt=1/2$. Thus
$-\log|\det H_{s,2}|\sim s^2/2$.

\subsection{All partitions}
For the full matrix a typical second-largest part is of order
$\sqrt{s}\log s$. To state the corresponding limit write
\[
 A=\frac{\sqrt{6s}}{\pi},\qquad L=\log A,\qquad
 B=L-\log L+\log(\pi^2/6),\qquad
 b_s=2AL(B+1),\qquad a_s=2AB ,
\]
where $s$ is sufficiently large. Let $\gamma_{\rm E}$ denote Euler's constant.

\begin{theorem}\label{thm:full}
For the $m=p(s)$ eigenvalues of $H_s$, counted with multiplicity,
\begin{equation}\label{eq:full-spectrum}
 \sup_{x\in\mathbb R}\left|
 \frac1m\#\left\{j:\frac{-\log|\lambda_j(H_s)|-b_s}{a_s}\le x\right\}
 -e^{-e^{-x}}(1+e^{-x})\right|=O(1/L).
\end{equation}
The determinant has the expansion
\begin{equation}\label{eq:full-det}
 -\frac{\log|\det H_s|}{p(s)}
 =b_s+a_s(\gamma_{\rm E}-1)+O(A/L).
\end{equation}
\end{theorem}
\begin{proof}
Choose a partition uniformly among all partitions of $s$. Let $a,b$
be its two largest parts, with $b=0$ for a singleton, let $\ell$ be
its length, and write $w$ for the corresponding $w_i$ in
Lemma~\ref{lem:singular}. We first establish a law for $-\log w$.

\paragraph{The two largest parts.}
By Pittel~\cite[Theorem~2.6 and (24)--(25)]{Pittel} with exponent $1/8$,
we can couple $(a,b,\ell)$ to
\begin{equation}\label{eq:couple}
 \left(\left\lceil A(L-\log E_1)\right\rceil,
       \left\lceil A(L-\log(E_1+E_2))\right\rceil,
       \left\lceil A(L-\log E'_1)\right\rceil\right)
\end{equation}
with failure probability $O(s^{-1/4}\log^3s)$. Here $E_1,E_2,E'_1$ are
independent mean-one exponential random variables. Indeed the length
is the largest part of the conjugate partition. Put $Z=-\log(E_1+E_2)$.
The density $t e^{-t}$ of $E_1+E_2$ gives
\[
 \Prob(Z\le x)=e^{-e^{-x}}(1+e^{-x}),\qquad
 \E Z=-\Gamma'(2)=\gamma_{\rm E}-1.
\]
In particular $Z$ has bounded density and finite second moment.

\paragraph{A uniform estimate for typical gaps.}
Consider the event $\mathcal E$ that the coupling succeeds and
\[
 a,\ell\le 5AL,\qquad b\ge AL/2,\qquad a-b\ge2.
\]
It has complement of probability $O(s^{-1/4}\log^3 s)$. For the model
in~\eqref{eq:couple}, the first two bounds fail with probability
$O(A^{-4})$ or smaller by the exponential tails. A gap of less than
two between the rounded largest parts implies
$\log(1+E_2/E_1)<2/A$, an event of probability $O(1/A)$.

On $\mathcal E$ improve the upper bound in~\eqref{eq:loggap} by
pairing $S\subseteq P$ with $P\setminus S$. Keep $q_S\le X(P)/2$.
Both beta factors are at most $\beta(X,u+q_S)$, by symmetry and
$X-X(P)\ge2u$. For $k=\#S$ we have $3k\le q_S$ and
$u+q_S\le X/2$. Hence
\[
 \frac{\beta(X,u+q_S)}{\beta(X,u)}
 \le\frac{\beta(X,u+3k)}{\beta(X,u)}
 \le \left(\frac{u+3\ell}{X-u-3\ell}\right)^{3k}.
\]
The ratio inside parentheses is $\rho=O(L/A)$. Consequently
$\B_P/\beta(X,u)\le2(1+\rho^3)^\ell=O(1)$ uniformly on $\mathcal E$.
Thus $-\log w=-\log\beta(X,u)+O(\log s)$. Expanding the binomial
coefficient for $u=O(AL)$ and $X=2s+\ell$ yields
\begin{align}
 -\log w
 &=u(\log(X/u)+1)+O(u^2/X+\log s)\notag\\
 &=2A(L+Z)\big(L+\log(\pi^2/6)+1-\log(L+Z)\big)+O(L^2)\notag\\
 &=b_s+a_s Z+O(AZ^2/L+L^2).
 \label{eq:taylor}
\end{align}
Here $s=(\pi^2/6)A^2$, $u=2A(L+Z)+O(1)$ and $L+Z\ge L/3$ for large
$s$. The last line follows by Taylor expansion at $Z=0$.

\paragraph{Passing to eigenvalues.}
On $\mathcal E\cap\{|Z|\le\sqrt L\}$ the error in~\eqref{eq:taylor}
is $O(A)$. The complementary probability is $o(1/L)$. The
Hardy--Ramanujan formula~\cite{HR} gives $\log p(s)=O(A)$, so
Lemma~\ref{lem:singular} changes each sorted log magnitude by at most
$O(A)$. Pair each $w_i$ with its corresponding singular value by
rank, breaking ties arbitrarily. The normalized difference from $Z$
is $O(1/L)$ outside the exceptional set. The bounded density of $Z$
proves~\eqref{eq:full-spectrum}.

\paragraph{Averaging the logarithms.}
It remains to control the contribution of the exceptional set to the
mean. For every nonterminal partition, Lemma~\ref{lem:gap-scale} with
$X\le3s$ and $u\le2a+1$ gives
\[
 0\le-\log w\ll (a+1)\log s .
\]
Indeed $\B_P\ge\beta(X,u)$ and $\binom Xu\le X^u$. The terminal value
also satisfies this bound. Without any restriction we have
$-\log w=O(s)$ by $\binom Xu\le2^X$. If $k=\lceil5AL\rceil$,
deleting one part of size at least $k$ and using conjugation gives
\[
 \Prob(\max(a,\ell)>5AL)
 \le 2s\,p(s-k)/p(s)=O(A^{-3}).
\]
The last estimate follows from the Hardy--Ramanujan formula since
$\pi\sqrt{2/3}(\sqrt{s-k}-\sqrt{s})\le-k/A$.
On the rest of $\mathcal E^c$, the bound is $O(AL^2)$.
These estimates imply $\E[(-\log w)\I_{\mathcal E^c}]=o(A/L)$.
The contribution of $b_s+a_s Z$ there is also $o(A/L)$ by
Cauchy--Schwarz. Taking expectations in~\eqref{eq:taylor} now gives
$\E[-\log w]=b_s+a_s(\gamma_{\rm E}-1)+O(A/L)$.
The determinant identity in Lemma~\ref{lem:singular} finishes the proof.
\end{proof}

\clearpage
\phantomsection

\Addresses
\end{document}